\documentclass[10pt,leqno]{amsart}
\usepackage{graphicx}
\usepackage{indentfirst,csquotes}

\usepackage{tikz}
\usetikzlibrary{arrows.meta, positioning}
\usepackage[expansion=false]{microtype}
\usepackage{secdot}
\usepackage{stmaryrd}
\usepackage{amssymb,amsthm,amsmath,mathtools}
\usepackage{paralist,titlesec,fancyhdr,etoolbox}
\newtheorem{theorem}{Theorem}[section]

\newtheorem{lemma}[theorem]{Lemma}
\newtheorem{proposition}[theorem]{Proposition}
\newtheorem{remark}[theorem]{Remark}
\newtheorem{corollary}[theorem]{Corollary}

\newtheorem{theoremA}{Theorem}

\newtheorem{propositionA}[theoremA]{Proposition}

\newtheorem{question}{Question}

\usepackage{xcolor, hyperref}
\definecolor{gal}{RGB}{0, 7, 111}

\hypersetup{
    colorlinks=true,
    citecolor=gal,
    linkcolor=gal,
    urlcolor=gal
}

\makeatletter
\renewcommand\@biblabel[1]{\textcolor{gal}{[#1]}}
\makeatother

\titleformat{\section}
{\normalfont\Large\bfseries\centering}
{\thesection}{1em}{}

\newcommand{\Q}{\mathbb{Q}}

\newcommand{\Z}{\mathbb{Z}}

\newcommand{\Zp}{\mathbb{Z}_p}

\newcommand{\fps}[1]{\llbracket #1 \rrbracket}

\newcommand{\Fp}{\mathbb F_p}
\newcommand{\Qp}{\mathbb Q_p}
\newcommand{\G}{\mathcal{G}}

\usepackage{lipsum}
\usepackage{tikz-cd}

\usepackage{tikz}
\usepackage{booktabs}
\usepackage{caption}
\usetikzlibrary{decorations.markings}

\begin{document}
\title{The local retraction property for pro-$p$ groups} 
\author{Pedro Cusinato}
\date{\today}
\email{cusinato.pedro@gmail.com}
\maketitle

\let\thefootnote\relax
\footnotetext{} 

\begin{abstract}
    A pro-$p$ group is said to have the local retraction property if each topologically finitely generated closed subgroup is a continuous retract of an open subgroup. We prove that virtually free pro-$p$ groups have the local retraction property. We also prove that every finitely presented pro-$p$ group which this property is either virtually abelian or large. Finally, we characterize the right-angled Artin pro-$p$ groups with this property.
\end{abstract} 

\bigskip

\section*{Introduction}\label{sec:introduction}

A subgroup $H$ of a group $G$ is a \textit{virtual retract} if there is some a finite-index subgroup $K$ of $G$ containing $H$ and a homomorphism $r:K\to H$ whose restriction to $H$ is the identity. Following Long and Reid \cite{long-reid}, we say that $G$ has the \textit{local retraction property} if each of its finitely generated subgroups is a virtual retract. Virtual retractions are a powerful tool in the study of the profinite topology of a group. A virtual retract of a residually finite group is closed in the profinite topology. Hence, a residually finite group with the local retraction property is subgroup separable (LERF). M. Hall's celebrated theorem \cite{hall} that finitely generated subgroups of free groups are free factors of finite-index subgroups implies that free groups have the local retraction property and are subgroup separable. This was also essentially how Scott \cite{scott} proved that surface groups are subgroup separable. Wilton generalized this to the class of limit groups in the remarkable paper \cite{wilton}, again by showing that these groups have the local retraction property, while Haglund and Wise \cite{complexes} proved that quasiconvex subgroups of word-hyperbolic fundamental groups of compact special complexes are separable by showing they are virtual retracts. 

A sistematic group-theoretic study of virtual retraction properties was done by Minasyan in \cite{minasyan2}. Recently, the interest of these properties by their own right has shown to be a valuable matter \cite{minasyan2, minasyan1, minasyan3,minasyan4, igor, asategui}. Minasyan observed that, unlike the virtual retraction property for cyclic subgroups, the local retraction property \textit{is not stable under finite extensions} by constructing an explicit counterexample \cite[1.7]{minasyan2}. Naturally, he asked whether virtually free groups have this property \cite[11.1]{minasyan2}\cite[20.59]{Kourovka}. Minasyan himself answered this question in the affirmative in a recent paper \cite{minasyan1}.

The pro-$p$ analogue of M. Hall's theorem was proved by Lubotzky \cite{lubotzky} for finitely generated free pro-$p$ groups and later extended to free pro-$p$ groups over arbitrary profinite spaces by Ribes \cite{ribes1}. As in the abstract setting, this implies that each topologically finitely generated subgroup of a free pro-$p$ group is a continuous retract of an open subgroup. Surface pro-$p$ groups (that is, pro-$p$ completions of surface groups) belong to the remarkable class of Demushkin pro-$p$ groups. These are precisely Poincaré duality pro-$p$ groups in dimension 2 and arise as Galois groups of maximal $p$-extensions of $p$-adic fields containing a $p$-th root of unity. Shusterman and Zalesskii proved that non-solvable Demushkin groups have the local retraction property \cite{demushkin} (in particular, this implies the pro-$p$ version of Scott's theorem). In the same paper, they studied the local retraction property by its own right, proving that this property is stable under free pro-$p$ products, establishing a pro-$p$ analogue of a theorem by Gitik, Margolis and Steinberg \cite[1.5]{kurosh}. Lopes and Zalesskii \cite[Section 5.1]{lucas} introduced a profinite analogue of the virtual retraction property for cyclic subgroups, establishing that the profinite completion of a right-angled Artin group has this property.

In this paper, we prove:

\begin{theoremA}\label{thm:main}
    A virtually free pro-$p$ group has the local retraction property.
\end{theoremA}

Minasyan's proof makes use of the Bass-Serre theory of groups acting on trees and, although there is indeed a rich theory of pro-$p$ groups acting on pro-$p$ trees, his proof does not apply in the context of pro-$p$ groups since it relies on essential properties of abstract trees that do not hold for pro-$p$ trees. For our proof, we relly on the description of finitely generated virtually free pro-$p$ groups as fundamental pro-$p$ groups of finite graphs of finite $p$-groups obtained by Herfort and Zalesskii in \cite{herfort1} and on an embedding theorem of Zalesskii for infinitely generated virtually free pro-$p$ groups \cite{zalesskii1}.

Snopce and Zalesskii have proved severel characterizations of when right-angled Artin pro-$p$ group is a Bloch-Kato pro-$p$ group in \cite{raags}, settling positively a conjecture of Quadrelli and Weigel. Their Theorem 1.2 states six different characterizations of such groups, from which we add the following:

\begin{propositionA}\label{thm:raags}
    Let $\Gamma$ be a finite simplicial graph and $G_\Gamma$ be the right-angled Artin pro-$p$ group associated with $\Gamma$. Then $G_\Gamma$ has the local retraction property if and only if it arises as a Galois group of a maximal $p$-extension of a fiedl containg a primitive $p$-th root of unity.
\end{propositionA}

Many abstract and pro-$p$ groups with the local retraction property are obtained through free constructions and therefore usually contain non-abelian free subgroups. We prove:

\begin{theoremA}\label{thm:tits}
    Let $G$ be a finitely presented pro-$p$ group with the local retraction property. Then either $G$ is virtually abelian or contains a non-abelian free pro-$p$ subgroup.
\end{theoremA}

A pro-$p$ subgroup is \textit{large} if an open subgroup admits a non-abelian free quotient. Theorem \ref{thm:tits} imply that finitely presented pro-$p$ groups with the local retraction property are either virtually abelian or large. In this direction, Minasyan has asked in \cite[11.4]{minasyan2} if there exists a finitely presented torsion-free group with the virtual retraction property for cyclic subgroups which is neither virtually abelian nor large. To our knowledge, his question is still open and Theorem \ref{thm:tits} has no abstract analogue.

\section{Preliminaries}\label{sec:preliminaries}

The profinite version of the Bass-Serre theory of groups acting on graphs was initiated by Gildenhuys and Ribes and developed by Ribes, Mel'nikov and Zalesskii (see \cite[6.7]{ribesbook}). However, it does not work in full strength (see Remark \ref{remark:bassserre}). In this section we recall the basics of the theory of pro-$p$ groups acting on pro-$p$ trees. The standard reference is \cite{ribesbook}.

We define a \textit{graph} $\Gamma$ as a set which is a disjoint union of subsets $V$ and $E$, together with maps
\[
    d_0,d_1:\Gamma\to V
\]
which restrict to the identity on $V$. We call $V$ the \textit{vertex set} of $\Gamma$ and $E$ the \textit{edge set} of $\Gamma$. A finite graph is \textit{connected} if its geometric realization is a connected topological space. A connected graph is a \textit{tree} if it is simply connected. A \textit{finite graph of pro-$p$ groups} $(\mathcal{G},\Gamma)$ over a finite connected graph $\Gamma$ consists of pro-$p$ groups $\G(m)$ for each $m\in\Gamma$ and continuous monomorphisms $\partial_i:\G(e)\to\G(d_i(e))$ for every $e\in E$ and $i=0,1$.

The \textit{fundamental pro-$p$ group} $\Pi_1(\G,\Gamma)$ of a finite graph of pro-$p$ groups $(\G,\Gamma)$ can be defined in various ways. Fix a spanning tree $T$ of $\Gamma$. We define $\Pi_1(\G,\Gamma)$ as the pro-$p$ group
\begin{equation}\label{eq:1}
    \left( F\amalg\coprod_{v\in V}\G(v)\right)/N,
\end{equation}
where $F$ is the free pro-$p$ group with basis $\{t_e,e\in E\}$ and $N$ is the closed normal subgroup generated by the set
\[
    \{t_e,e\in E\cap T\}\cup\{\partial_1(g)^{-1}t_e\partial_0(g)t_e^{-1},g\in\G(e),e\in E\};
\]
see \cite[6.2.3(c)]{ribesbook}. The pro-$p$ group $\Pi_1(\G,\Gamma)$ is independent of the choice of $T$ \cite[6.2.4]{ribesbook}.

We may also define $\Pi_1(\G,\Gamma)$ by is universal property. A \textit{specialisation} from the graph of groups $(\G,\Gamma)$ to a pro-$p$ group $H$ is a pair $(\Theta,\mathcal{T})$ consisting of a collection $\Theta$ of homomorphisms $\theta_m:\G(m)\to H$ for each $m\in\Gamma$, and an assignment $\mathcal{T}:E\to H, e\mapsto t_e$, such that:
\begin{itemize}
    \item[(i)] for each $e\in E\cap T$, $t_e=1$;
    \item[(ii)] for each $e\in E$ and $g\in\mathcal{G}(e)$, $\theta_{d_1(e)}(\partial_1(g))=t_e\theta_{d_0(e)}(\partial_0(g))t_e^{-1}$.
\end{itemize}

The fundamental pro-$p$ group of $(\mathcal{G},\Gamma)$ is the universal specialisation in the following sense: it consists of a specialisation $(\Theta,\mathcal{T})$ to a pro-$p$ group $\Pi_1(\mathcal{G},\Gamma)$ such that for each specialisation $(\Delta,\mathcal{V})$ from $(\mathcal{G},\Gamma)$ to a pro-$p$ group $H$, there is a unique continuous homomorphism $\varphi:\Pi_1(\mathcal{G},\Gamma)\to H$ such that $\varphi\circ\theta_v=\delta_v$ for all $v\in V$ and $\varphi(t_e)=t_e'$ for all $e\in E$. See \cite[6.1-2]{ribesbook}.

\[
\begin{tikzpicture}[>=stealth, baseline=(current bounding box.center)]
  \node (A) at (0,0) {$(\mathcal{G},\Gamma)$};
  \node (B) at (0,2) {$\Pi_1(\mathcal{G},\Gamma)$};
  \node (C) at (4,0) {$H$};

  \draw[->] (A) -- (B) node[midway,left] {$(\Theta,\mathcal{T})$};
  \draw[->] (A) -- (C) node[midway,below] {$(\Delta,\mathcal{V})$};
  \draw[->] (B) -- (C) node[midway,above] {$\varphi$};
\end{tikzpicture}
\]

The homomorphisms $\theta_v$ are precisely the natural homomorphisms from $\mathcal{G}(v)$ to $\Pi_1(\mathcal{G},\Gamma)$ as defined in (\ref{eq:1}), and $\mathcal{T}$ is precisely the assignment from $e\mapsto t_e$ in the same equation.

\begin{remark}
    If all vertex groups are finitely generated as pro-$p$ groups, $\Pi_1(\G,\Gamma)$ may be defined as the pro-$p$ completion of the abstract fundamental group $\pi_1^{\text{abs}}(\mathcal{G},\Gamma)$, since every finite-index subgroup of a finitely generated pro-$p$ group is open. See \cite[6.5.1]{ribesbook}.
\end{remark}

\begin{remark}\label{remark:profinitegraphs}
    We may also define the fundamental pro-$p$ group of an arbitrary profinite graph of pro-$p$ groups, but the general construction is unnecessary for this paper. See \cite[6.2]{ribesbook}.
\end{remark}

Notice that in our definition the homomorphisms $\theta_v$ do not need to be injective, in contrast to the abstract case, where injectivity is automatic. We are mainly interested in \textit{injective} finite graphs of pro-$p$ groups, that is, graphs of groups for which $\theta_v$ is a monomorphism for each $v\in V$. For injective graphs of groups, we always identify the monomorphisms $\theta_v$ with inclusions.

\begin{remark}
    If $(\mathcal{G},\Gamma)$ is not injective, we may construct an injective graph of pro-$p$ groups $(\overline{\mathcal{G}},\Gamma)$ by replacing vertex and edge groups with their image in $\Pi_1(\mathcal{G},\Gamma)=\Pi_1(\overline{\mathcal{G}},\Gamma)$.
\end{remark}

The fundamental pro-$p$ of a finite graph of pro-$p$ groups generalizes the usual free constructions in the pro-$p$ category. Indeed, for a graph with two vertices and one edge between them,

\begin{center}
\begin{tikzpicture}[
    directed/.style={
        postaction={decorate},
        decoration={
            markings,
            mark=at position 0.5 with {\arrow{>}}
        }
    }
]
    \node[fill=black, circle, inner sep=2pt,
          label=above:{$\mathcal{G}(u)$}] (u) at (0,0) {};
    \node[fill=black, circle, inner sep=2pt,
          label=above:{$\mathcal{G}(v)$}] (v) at (3,0) {};
    \draw[directed] (u) -- node[below] {$\mathcal{G}(e)$} (v);
\end{tikzpicture}
\end{center}
the fundamental pro-$p$ group is the free pro-$p$ amalgamated product $\mathcal{G}(u)\amalg_{\mathcal{G}(e)}\mathcal{G}(v)$. When $\mathcal{G}(e)=1$, we recover the free pro-$p$ product $\mathcal{G}(u)\amalg\mathcal{G}(v)$. For a graph with one vertex with one loop,

\begin{center}
\begin{tikzpicture}[
    directed/.style={
        postaction={decorate},
        decoration={
            markings,
            mark=at position 0.25 with {\arrow{>}}
        }
    }
]
    \coordinate (v) at (0,0);
    \draw[directed] (v)
        .. controls (-0.9,0.8) and (-2.0,0.7) .. (-2.0,0)
        .. controls (-2.0,-0.7) and (-0.9,-0.8) .. (v);
    \fill (v) circle (2pt);
    \node[right] at (v) {$\mathcal{G}(v)$};
    \node[left] at (-2.0,0) {$\mathcal{G}(e)$};
\end{tikzpicture}
\end{center}
the fundamental pro-$p$ group is the pro-$p$ HNN extension $\operatorname{HNN}(\mathcal{G}(v),\partial_1(\mathcal{G}(e)),f)$, where $f:\partial_1(\mathcal{G}(e))\to\partial_0(\mathcal{G}(e))$ is the natural isomorphism.

\begin{remark}\label{remark:bassserre}
    The main theorem of the Bass-Serre theory of groups acting on trees states that a group $G$
 acting on a tree $T$
 is the fundamental group of a connected graph of groups whose vertex and edge groups are the stabilizers of certain vertices and edges of $T$. The pro-$p$ version of this theorem does not hold in general. See the discussion in \cite[6.6]{ribesbook}.
\end{remark}

A celebrated theorem of Serre is that torsion-free virtually free pro-$p$ groups are free \cite{serre}. The situation is much more subtle in the presence of torsion. Herfort and Zalesskii gave a characterization of finitely generated virtually free pro-$p$ groups in \cite{herfort1}:

\begin{theorem}\cite[1.1]{herfort1}\label{thm:herfort-zalesskii}
    Let $G$ be a finitely generated virtually free pro-$p$ group and $F$ be an open free subgroup of $G$. Then $G$ is the fundamental pro-$p$ group of a finite graph of finite $p$-groups of order at most $[G:F]$.
\end{theorem}

Finite generation is crucial in Theorem \ref{thm:herfort-zalesskii}. Indeed, in \cite{herfort2}, the authors gave an example of an infinitely generated virtually free pro-$p$ group which is not the fundamental group of a profinite graph of finite $p$-groups, even though it acts on a pro-$p$ tree with finite vertex stabilizers, as proved in \cite{zalesskii1}. In the same paper, Zalesskii also proves that:

\begin{theorem}\cite[see the proof of 1.1]{zalesskii1}\label{col:zalesskii}
    Every virtually free pro-$p$ group embeds in a semidirect product $E=F(X,*)\rtimes P$, where $P$ is a finite $p$-group that acts by permuting the pointed profinite basis $(X,*)$ of the free pro-$p$ group $F(X,*)$.
\end{theorem}


Let $G$ be a pro-$p$ group acting trivially on $\Fp$. Recall that group $G$ is finitely presented if it is finitely generated (that is, if $H^1(G,\Fp)$ is finite) and $H^2(G,\Fp)$ is finite. We say that a pro-$p$ group is \textit{coherent} if every finitely generated subgroup is finitely presented.

\begin{remark}\label{remark:coherence}
    A finitely presented pro-$p$ group $G$ with the local retraction property is coherent. Indeed, if $H$ is a finitely generated subgroup of $G$, there is a retraction $r$ of an open subgroup $K$ of $G$ onto $H$. Since $K$ is open in $G$, it is finitely presented. Let $\iota:H\to K$ be the inclusion. Since $r\circ\iota=\operatorname{id}_H$, it follows that $r^*:H^2(H,\Fp)\to H^2(K,\Fp)$ is injective, so that $H^2(H,\Fp)$ is finite.  
\end{remark}

The following theorem is noted in the introduction to \cite{dessislava}:

\begin{theorem}\cite[Introduction]{dessislava}\label{thm:kernel}
    Let $G$ be a finitely presented pro-$p$ group and let $\varphi:G\twoheadrightarrow\Z_p$ be an epimorphism. If $G$ contains no non-abelian free pro-$p$ subgroup, then $\ker\varphi$ is finitely generated.
\end{theorem}

\section{Finitely presented pro-$p$ groups.}\label{sec:generalities}

In this section we prove Proposition \ref{thm:raags} and Theorem \ref{thm:tits}. 

\subsection{Preliminary results.}\label{sec:generalities.prel} The following result is a pro-$p$ analogue of \cite[5.6]{minasyan2}.

\begin{proposition}\label{prop:directproduct}
    The local retraction property for pro-$p$ groups is stable under direct products with finitely generated virtually abelian pro-$p$ groups.
\end{proposition}

\begin{proof}
    Let $G$ be a pro-$p$ group with the local retraction property and $V$ a finitely generated virtually abelian pro-$p$ group. Also let $G$ be an open normal subgroup of $V$ which is free abelian pro-$p$. Given a finitely generated subgroup $H$ of $G\times V$, let $\pi_G:G\times V\to G$ and $\pi_V:G\times V\to V$ be the natural projections and set $J=\pi(H)$, $B_0=B\cap H\leq V$. The group $H$ acts on $B$ by conjugation, and this action factors through the finite $p$-group $P=\pi_V(H)B/B$. Extending scalars to $\Q_p$, we obtain a $\Q_p$-vector space $B'=B\otimes_{\Zp} \Q_p$ and a $P$-invariant subspace $D'\leq B'$ such that $B'=B_0'\oplus D'$. Set $D=D'\cap B$. SInce $B_0D=B_0+D$ spans $B'$ over $\Qp$, it is open in $B$. The group $HD$ projects onto $J$ and contains $B_0D$. Therefore it is open in $J\times V$. Since $H$ normalizes $D$, $HD=D\rtimes H$. Since $G$ has the local retraction property, there is an open subgroup $U$ of $G$ containing $J$ and a retraction $r:U\to J$. Thus the epimorphism $\rho=(r,\operatorname{id}_V):U\to V\to J\times V$ is a retraction. Therefore, $\rho^{-1}(HD)$ is an open subgroup of $G\times V$ containing $HD$ as a retract. Since $H$ is a retract of $HD$, it is a retract of $\rho^{-1}(HD)$ and the result follows.
\end{proof}

\begin{lemma}\label{lem:twogenerated}
    Let $G$ be a finitely presented pro-$p$ group with the local retraction property, and $A$ be an abelian normal subgroup of $G$. For every $a\in A,g\in G$, $\langle a,g\rangle$ is virtually abelian.
\end{lemma}

\begin{proof}
    Let $H=\langle a,g\rangle$ and $K=H\cap A$. The quotient $H/K$ is procyclic, generated by the image of $g$. If $H/K$ is finite, the statement is obvious since $K$ is abelian. If $H/K$ is not finite, it is isomorphic to $\Z_p$. Since $H$ is metabelian, it does not contain a non-abelian free pro-$p$ subgroup. Since $G$ is coherent by Remark \ref{remark:coherence}, $H$ is finitely presented and we may apply Theorem \ref{thm:kernel} to conclude that $K$ is finitely generated.

    Since $H$ has the local retraction property, there is an open subgroup $V$ of $H$ such that $V=N\times K$ since $K$ is normal in $H$, where $N$ is some subgroup of $H$. Since $N\cong V/K\leq H/K$, $N$ is abelian. Hence, $V$ is abelian and $H$ is virtually abelian.
\end{proof}

It is obvious that finitely generated abelian pro-$p$ groups have the local retraction property. One can check that in the abelian pro-$p$ group $\prod_n \Z/{p^n\Z}$, the procyclic subgroup generated by $g=(1,1,1,\dots)$ is not a virtual retract. The following result, which we will need, characterizes the abelian pro-$p$ groups with this property:

\begin{lemma}\label{lem:abelian}
    An abelian pro-$p$ group has the local retraction property if and only if its torsion subgroup is closed.
\end{lemma}

\begin{proof}
    Let $A$ be an abelian pro-$p$ group with the local retraction property and let $T=\operatorname{tor}A$. If $T$ is not closed, choosesome $a\in\overline{T}-T$ and a retraction $r:U\to\langle a\rangle$ from an open subgroup $U$ of $A$ onto $\langle a\rangle$. Since $\langle a\rangle$ is torsion-free, $a\in\overline{T\cap U}\leq\ker r$, a contradiction.

    Now let $A$ be an abelian pro-$p$ group with closed torsion subgroup $T$. We use additive notation. By \cite[4.3.4]{RZ}, we have that $A=T\oplus B$, where $B$ is a free abelian pro-$p$ group. Let $H=F\oplus P$ be a finitely generated subgroup of $A$, with $F\cong\Zp^d$ and $P$ finite. Since $F\cap T=0$, we may choose $d$ coordinates of $B$ such that the corresponding projection $\pi:A\to\Zp^d$ is injective on $F$. As $\pi(F)$ is open in $\Zp^d$, the subgroup $U=\pi^{-1}(\pi(F))=F\oplus\ker\pi$ is open in $A$. Since $P\leq\ker\pi$ is finite, there exists an open subgroup $L$ of $\ker\pi$ such that $P\cap L=0$. Hence, $H=F\oplus P$ is a direct summand of the open subgroup $F\oplus P\oplus L$ of $A$.
\end{proof}

The following is the core technical tool for the proof of Theorem \ref{thm:tits}:

\begin{lemma}\label{lem:boundingrank}
    Let $G$ be a finitely presented pro-$p$ group with the local retraction property, and let $A$ be an abelian normal subgroup of $G$. There is an integer $b=b(G,A)$ such that every free abelian pro-$p$ subgroup of $A$ of finite rank has rank at most $b$.
\end{lemma}

\begin{proof}
    Let $T=\operatorname{tor}A$ and $B=A/T$. By Lemma \ref{lem:abelian}, $T$ is closed so that $A=B\oplus T$. Fix $g\in G$. By Lemma \ref{lem:twogenerated}, $\langle a,g\rangle$ is virtually abelian for every $a\in A$. Thus there exist $m,n\geq0$ such that $[a^{p^m},g^{p^n}]=1$. Since $B$ is torsion-free, it follows that
    \[
        B=\bigcup_{n\geq0} C_B(g^{p^n})
    \]
    By Baire's category theorem, $C_B(g^{p^n})$ is open in $B$ for some $n$. Since $B$ is abelian and torsion-free, this implies that $C_B(g^{p^n})=B$.

    Let $K$ be the kernel of the action of $G$ on $B$. By the previous paragraph, $G/K$ is a finitely generated torsion pro-$p$ group and therefore finite by \cite[Theorem 1]{zelmanov2}. In particular, $K$ is open in $G$ and $A/T\leq Z(K/T)$.
    
    Now let $D$ be a finitely generated torsion-free subgroup of $A$. Since $K$ has the local retraction property, there is an open subgroup $V$ of $K$ containing $D$ and a retraction $s:V\to D$. Denote by $\pi:K\to K/T$ the natural projection. Since $D$ is torsion-free, $s$ is trivial on $V\cap T$ and therefore induces a retraction
    \[
        \overline{s}:\pi(V)\to\pi(D).
    \]
    Composing the transfer from $K/T$ to $\pi(V)^\text{ab}$ with the homomorphism induced by $\overline{s}$, we obtain a homomorphism $\theta:K/T\to\pi(D)$. Since $\pi(D)$ is central in $K/T$, the transfer formula yields
    \[
        \theta(x)=x^{[K:VT]} \text{ for every } x\in \pi(D).
    \]
    Hence, $\theta(K/T)$ is open in $\pi(D)$. As $\pi(D)\cong D$ is free abelian pro-$p$ of finite rank, we obtain
    \[
        d(D)=d(\theta(K/T))\leq d(K/T).
    \]
    Thus we may set $b=d(K/T)$, which depends only on $G$ and $A$.
\end{proof}

\subsection{Proofs of Proposition \ref{thm:raags} and Theorem \ref{thm:tits}.}\label{sec:generalities.proofs} The following is in fact equivalent to Proposition \ref{thm:raags}:

\begin{proposition}[cf. \cite{raags}]\label{prop:raags}
    For a finite simplicial graph $\Gamma$, the right-angled Artin pro-$p$ group $G_\Gamma$ has the local retraction property if and only if $\Gamma$ contains neither of the following as an induced subgraph:
\\
    \begin{center}
\begin{tikzpicture}
    \draw[gray, thin] (0,0) -- (3,0) -- (3,1.8) -- (0,1.8) -- cycle;
    \foreach \x/\y in {0/0, 3/0, 3/1.8, 0/1.8}
        \fill (\x,\y) circle (2.5pt);
    \node at (1.5,-0.35) {$C_4$};

    \draw[gray, thin] (5.3,1.2) -- (10.3,1.2);
    \foreach \x in {5.3,6.9667,8.6333,10.3}
        \fill (\x,1.2) circle (2.5pt);
    \node at (7.8,0.85) {$L_3$};
\end{tikzpicture}
\end{center}
\end{proposition}

\begin{proof}
    If $\Gamma$ does not induce either $C_4$ or $L_3$, by \cite[1.2]{raags} $G_\Gamma$ can be constructed by direct products with $\Zp$ and free pro-$p$ products. By Proposition \ref{prop:directproduct} and \cite[1.4]{demushkin}, $G_\Gamma$ has the local retraction property.

    On the other hand, if $\Gamma$ induces $C_4$, $G_\Gamma$ contains $F_2\times F_2$, which is not coherent by \cite[1.6]{raags} and therefore does not have the local retraction property by Remark \ref{remark:coherence}. If it contains $L_3$, $G_\Gamma$ contains the group $G_{L_3}$, which is given by the pro-$p$ presentation
    \[
        \langle a,b,c,d \ | \ [a,b]=[b,c]=[c,d]=1\rangle.
    \]
    Set
    \[
        t=b, x=ab^{-1}, y=bc^{-1}, z=dc^{-1},
    \]
    we obtain the following alternative pro-$p$ presentation for $G_{L_3}$:
    \[
        \langle x,y,z,t \ | \ x^t=x, y^t=y, z^t=z^y \rangle.
    \]
    This shows that $G_{L_3}=H\rtimes\Zp$, where $H=\langle x,y,z\rangle\cong F_3$. Suppose that there is an open subgroup $U$ of $G_{L_3}$ containing $H$ and a retraction $r: U\to H$. Since $U$ is open, we have $t^{p^n}\in U$ for some $n\geq 1$. Since $t^{p^n}$ commutes with both $x$ and $y$, so does $r(t^{p^n})\in H$. Since $H$ is free on $\{x,y,z\}$, it follows that $r(t^{p^n})=1$. But the relations of $G_{L_3}$ imply that $z^{t^{p^n}}=z^{y^{p^n}}$. Applying $r$, we obtain that $z=z^{y^{p^n}}$, contradicting the freeness of $H$. Therefore $G_{L_3}$ does not possess the local retraction property. Thus neither does $G_\Gamma$.
\end{proof}

\begin{remark}\label{remark:amalgams}
    We may write $G_{L_3}$ as a free pro-$p$ amalgamated product $(\Z_p\times F_2)\amalg_{\Zp}\Zp^2$. In particular, the local retraction property is not stable under free pro-$p$ products with procyclic amalgamation even when the amalgamated subgroup is a retract of both factors.
\end{remark}

Proposition \ref{thm:raags} is now clear modulo \cite[1.2]{raags}.

\begin{proof}[Proof of Proposition \ref{thm:raags}]
    By Proposition \ref{prop:raags}, $G_\Gamma$ has the local retraction property if and only if $\Gamma$ induces neither $C_4$ nor $L_3$. By \cite[1.2]{raags} this is equivalent to $G_\Gamma$ being a maximal pro-$p$ Galois group of some field $k$ with a primitive $p$-th root of unity.
\end{proof}

\begin{proof}[Proof of Theorem \ref{thm:tits}]
    Let $G$ be a finitely presented pro-$p$ group with the local retraction property which does not contain a non-abelian free pro-$p$ subgroup. Suppose that $G$ is not virtually abelian. By Zelmanov's theorem \cite[Theorem 1]{zelmanov2} shows that $G$ has an infinite procyclic subgroup $C'$. By the local retraction property, there is a retraction $U\twoheadrightarrow C'\cong\Zp$ from an open subgroup $U$ onto $C'$. Its kernel $N_1$ is finitely generated by Theorem \ref{thm:kernel} and therefore there is a retraction $V\twoheadrightarrow N_1$ from an open subgroup $V$ of $U$ with kernel $C_1$. Since $N_1$ is normal in $U$, $V=N_1\times C_1$. Notice that $C_1\cong V/N_1\leq_o U/N_1\cong C'\cong\Zp$, so that $C_1$ is isomorphic to $\Zp$. In short, $G$ is virtually $N_1\times C_1$, where $C_1\cong \Zp$. Further, $N_1$ is not virtually abelian (and in particular is infinite), and since $G$ is coherent by Remark \ref{remark:coherence}, $N_1$ is a finitely presented pro-$p$ group with the local retraction property. By the same argument, we obtain that $N_1$ is virtually $N_2\times C_2$, with $C_2\cong\Zp$. Iterating, we obtain that for each $m$, there is an open subgroup $V_m$ of $G$ which is of the form
    \[
        N_m\times C_1\times\dots\times C_m,
    \]
    where each $C_i$ is isomorphic to $\Zp$. Notice that $V_{m+1}\leq V_m$ for all $m$. Let $S_m$ be the normal core of $V_m$ in $G$. Since $C_1\times\dots\times C_m$ is central in $V_m$, we have that
    \[
        (C_1\cap S_m)\times\dots\times(C_m\cap S_m)\leq Z(S_m)\trianglelefteq G.
    \]
    The left-hand side of the inclusion above is a free abelian pro-$p$ group of rank $m$. Since $S_j\leq S_i$ for $i\leq j$, $[Z(S_i),Z(S_j)]=1$. Hence the subgroup $A=\langle Z(S_1),Z(S_2),\dots\rangle$ is an abelian normal subgroup of $G$ containing free abelian pro-$p$ subgroups of arbitrarily large ranks. This contradicts Lemma \ref{lem:boundingrank}. Therefore $G$ is virtually abelian.
\end{proof}

\begin{corollary}\label{col:analytic/solvable}
    If a finitely presented pro-$p$ group with the local retraction property is either $p$-adic analytic or solvable, then it is virtually abelian.
\end{corollary}

\begin{corollary}\label{col:extensions}
    Let $G$ be a finitely presented pro-$p$ group with the local retraction property and let $N$ be a finitely generated normal subgroup. Then either $N$ or $G/N$ is virtually abelian.
\end{corollary}

\begin{proof}
    Since $N$ is normal and finitely generated, there is some open subgroup $U$ of $G$ such that $U=N\times K$ for some subgroup $K$ of $G$. Notice that $K\cong U/N$ is open in $G/N$ and that both $N$ and $K$ are finitely presented by Remark \ref{remark:coherence}. If neither $N$ nor $K$ is virtually abelian, then by Theorem \ref{thm:tits}, both contain $F_2$. Therefore $G$ contains $F_2\times F_2=G_{C_4}$, which does not have the local retraction property by Proposition \ref{prop:raags}. Therefore either $N$ or $K$ is virtually abelian.
\end{proof}

\begin{remark}\label{remark:normalvirtualretracts}
    For a normal virtual retract $N$ in a profinite group $G$, we can see, as above, that $G$ is virtually a direct product $N\times K$. This raises the question $K$ can be chosen to be normal in $G$ – that is, if a normal virtual retract admits a normal virtual complement. This was asked in the context of abstract groups by Merladet and Minasyan in \cite[4.9]{minasyan3} and answered positively by Touikan \cite[Theorem B]{touikan}; his methods were adapted by the author to profinite groups \cite[Theorem C]{cusinato}.
\end{remark}

\begin{remark}
    The finite presentability hypothesis of Theorem \ref{thm:tits} cannot be weakened to finite generation. Indeed, one can adapt the proof of Minasyan in \cite[1.7]{minasyan2} to show that the pro-$p$ lamplighter group $\Fp\fps{T}\rtimes\Zp$ with $\Zp$ acting by multiplication by $1+T$ has the local retraction property. This is a two generated solvable pro-$p$ group which is not virtually abelian. 
\end{remark}

\section{Virtually free pro-$p$ groups}\label{sec:virtuallyfree}

We first prove the finitely generated case of Theorem \ref{thm:main}.

\begin{theorem}\label{thm:finitely-generated}
    A finitely generated virtually free pro-$p$ group has the local retraction property.
\end{theorem}

We shall need first the following:

\begin{lemma}\label{lemma}
    Let $G$ be a finitely generated virtually free pro-$p$ group and let $H$ be a finitely generated closed subgroup of $G$. For each open normal subgroup $M$ of $G$, there are open normal subgroups $N\leq R\leq M$ of $G$ such that
    \begin{itemize}
        \item[(i)] every finite subgroup of $HN$ has the same image modulo $R$ as some finite subgroup of $H$;
        \item[(ii)] if $A$ and $B$ are finite subgroups of $H$ such that $AR=BR$, then there is some $k\in H\cap M$ such that $A^k=B$. 
    \end{itemize}
\end{lemma}

\begin{proof}
    Since $G$ and $H$ are finitely generated and virtually free, by Theorem \ref{thm:herfort-zalesskii} and \cite[7.1.2]{ribesbook} both $G$ and $H$ have only finitely many conjugacy classes of finite subgroups. Let $K=H\cap M$. Since $K$ is a profinite group, subgroups whose images are $K$-conjugate in every finite quotient of $G$ are $K$-conjugate in $G$. There are also only finitely many conjugacy classes of finite subgroups of $H$ under conjugation by $K$, and we may therefore choose some $R\trianglelefteq_o G$, with $R\leq M$, such that non $K$-conjugate finite subgroups of $H$ are not $K$-conjugate in $G/R$. This gives $(ii)$.
    
    Since $R$ is open in $G$, there are also only finitely many $R$-conjugacy classes of finite subgroups of $G$. Let $C$ be such a class that does not intersect $H$. For each $N\trianglelefteq_o G$ lying in $R$, the closed subsets $X_N:=\{g\in R \ | \ C^g\subset HN\}$ have empty intersection since $\bigcap_N HN=H$. By compactness, there is some $N$ such that $X_N$ is empty. Since there are only finitely many such classes, we may shrink $N$ to an open normal subgroup of $G$ such that every finite subgroup of $HN$ is $R$-conjugate to a subgroup of $H$.
\end{proof}

Now let $G$ be a finitely generated virtually free pro-$p$ group and let $H$ be a finitely generated subgroup of $G$. Recall that the Frattini subgroup $\Phi(H)$ of $H$ is open since $H$ is finitely generated. Let $M$ be an open normal subgroup of $G$ that is free and satisfies $K=M\cap H\leq\Phi(H)$. Let $N$ and $R$ be the subgroups of $G$ given by Lemma \ref{lemma}.

Set $U=HN\leq_o G$. Since $U$ is finitely generated and virtually free, by Theorem \ref{thm:herfort-zalesskii}, $U$ is isomorphic to the fundamental pro-$p$ group $\Pi_1(\G,\Gamma)$ of a finite connected graph of finite $p$-groups $(\G, \Gamma)$. Let $T$ be a maximal tree of $\Gamma$.

\begin{theorem}\label{thm:retraction}
    There is a retraction $r:U\twoheadrightarrow H$.
\end{theorem}

\begin{proof}
    By the choice of $N$, for each vertex $v$, there is some finite subgroup $Q_v$ of $H$ such that $\G(v)R=Q_vR$. Since $R$ is torsion-free, the natural map $\G(v)\to G(v)R/R=Q_vR/R\cong Q_v/(Q_v\cap R)=Q_v$ is an isomorphism, which we denote by $f_v$. Notice that $f_v(g)R=gR$ for all $g\in\G(v)$. Since $U=HN$ and $N\leq R$, for each edge $e$ we may choose $z_e\in H$ such that $z_eR=t_eR$. For convenience, when $e\in T$, we let $z_e=1$.
    
    For each edge $e$, the subgroups
    \[
        z_e f_{d_0(e)}(\partial_0(\G(e)))z_e^{-1} \text{ and } f_{d_1(e)}(\partial_1(\G(e)))
    \]
    are congruent modulo $R$ by the choice of $z_e$. By Lemma \ref{lemma} $(ii)$, there is some $k_e\in K$ such that
    \[
        f_{d_1(e)}(\partial_1(g))=k_ez_ef_{d_0(e)}(\partial_0(g))z_e^{-1}k_e^{-1} \text{ for all } g\in\G(e).
    \]
    Indeed, Lemma \ref{lemma} shows that both sides of this equation are in $f_{d_1}(\partial_1(\G(e)))$ and by the definitions of $f_v,k_e$ and $z_e$ are equal modulo $M$, but $M\cap f_{d_1(e)}(\partial_1(\G(e)))=1$. Let $w_e=k_ez_e$. Since $K,R\leq M$, $w_eM=t_eM$. Further, $w_e\in K$ when $e\in T$. Fix a vertex $v_0\in\Gamma$. We define for each vertex $v$ elements $c_v\in K$ in the following recursive way:
    \[
        c_{v_0}=1, \ c_{d_1(e)}=c_{d_0(e)}w_e^{-1} \text{ for each edge $e$ in $T$.}
    \]
    Since $T$ is a tree, these equations uniquely determine the elements $c_v$.

    Let $f_v'(g)=c_vf_v(g)c_v^{-1}$ for every $g\in\G(v)$ and $t_e'=c_{d_1(e)}w_ec_{d_0(e)}^{-1}\in H$ for every edge $e$. We wish to define a continuous homomorphism
    \[
        s:U=\Pi_1(\G,\Gamma)\to H \text{ such that } s|_{\G(v)}=f_v' \text{ and } s(t_e)=t_e'.
    \]
    By construction, $t_e'=1$ for every $e\in T$. Also, a straightforward computation shows that
    \[
        t_e'f_{d_0(e)}'(\partial_0(g))t_e'^{-1}=f_{d_1(e)}'(\partial_1(g)).
    \]
    Thus the maps $\{f_v':\G(v)\to H\}$ and the assignment $E\to H, e\mapsto t_e'$ define a specialisation from $(\G,\Gamma)$ to $H$. By the definition of the fundamental group, we obtain $s$.

    Since $c_v\in K$, $K,R\leq M$ and $w_eM=t_eM$, we have that
    \[
        f_v'(g)\equiv g\mod M \text{ for all $g\in\G(v)$ and } t_e'\equiv t_e\mod M \text{ for all edges } e.
    \]
    Therefore $s(u)\equiv u\mod M$ for all $u\in U$. Consequently, $s(h)h^{-1}\in H\cap M=K\leq \Phi(H)$ for all $h\in H$ and $s|_H$ induces the identity modulo Frattini, so that $s|_H$ is surjective. Since $H$ is finitely generated, it is Hopfian, so that $s|_H$ is an automorphism. Therefore $r=(s|_H)^{-1}\circ s$ is a retraction from $U$ onto $H$.
\end{proof}

Since $H$ was arbitrary, Theorem \ref{thm:finitely-generated} is now clear. We now use Theorem \ref{col:zalesskii} to reduce the theorem to the finitely generated case.

\begin{proof}[Proof of Theorem \ref{thm:main}]
    By Theorem \ref{col:zalesskii}, we may embed a virtually free pro-$p$ group into a semidirect product $E=F(X,*)\rtimes P$, where $P$ is a finite $p$-group and acts by permuting elements of the pointed profinite basis $(X,*)$ of the free pro-$p$ group $F=F(X,*)$. Since the local retraction property is inherited by closed subgroups, it is sufficient to prove it for $E$.

    Let $H$ be a finitely generated subgroup of $E$ and set $K=H\cap F$. Since $K$ is an open normal subgroup of $H$, it is finitely generated. Therefore its Frattini subgroup $\Phi(K)$ is open. Choose an open normal subgroup $J$ of $E$ such that $J\cap K\leq\Phi(K)$.

    Let $(Y,*')$ denote the image of $(X,*)$ under the natural epimorphism $E\twoheadrightarrow E/J$. Also let $L=F(Y,*')$. The finite $p$-group $P$ acts on $(Y,*')$ by conjugation, and the $P$-equivariant map $(X,*)\to (Y,*')$ induces an epimorphism
    \[
        q:E\to Q=L\rtimes P,
    \]
    which restricts to the identity on $P$. Consider also the homomorphism $u:Q\to E/J$ which is the inclusion on $(Y,*')$ and sends $P$ to its natural image in the quotient map $p:E\twoheadrightarrow E/J$. Notice that $p$ factors as $u\circ q$, which shows that $\ker q\leq J$. Also, since $q$ preserves the projection to $P$, $\ker q\leq F$. Therefore $\ker q\leq J\cap F$.
    
    Let $N=K\cap\ker q\leq K\cap F\cap J\leq \Phi(K)$. We claim that $N=1$. Indeed, since $K\leq F$, the image $q(K)$ lies in $L$: it is, therefore, free pro-$p$, so that the short exact sequence
    \[
        1\to N\to K\to q(K)\to 1
    \]
    splits for a monomorphism $s:q(K)\to K$. It follows that $K=N\rtimes s(q(K))=\Phi(K)s(q(K))$ since $N\leq\Phi(K)$. It follows that $s(q(K))=K$, showing that $N=1$.

    Since $\ker q\leq F$, $H\cap\ker q=H\cap F\cap \ker q=K\cap\ker q=1$. Thus $q|_H$ is an isomorphism from $H$ to $q(H)$.

    By Theorem \ref{thm:finitely-generated}, $Q$ has the local retraction property. Therefore, there is an open subgroup $V$ of $Q$ containing $q(H)$ and a retraction $\rho:V\to q(H)$. We set $U=q^{-1}(V)$, so that $H\leq U\leq_o G$. The composition
    \[
        r=(q|_H)^{-1}\circ\rho\circ q:U\to H
    \]
    is a continuous homomorphism such that $r(h)=h$ for all $h\in H$. Therefore $H$ is a virtual retract of $E$. Since $H$ was arbitrary, $E$ has the local retraction property.
\end{proof}

\begin{remark}
    We may adapt the proof of Theorems \ref{thm:finitely-generated} and \ref{thm:retraction} to prove that every fundamental pro-$p$ group of a profinite graph of finite pro-$p$ groups has the local retraction property. By Theorem \ref{col:zalesskii}, every virtually free pro-$p$ group embeds in such a group and Theorem \ref{thm:main} would be proved directly. However, this would increase considerably terminology and notation. See \cite[6.2]{ribesbook}.
\end{remark}

\begin{remark}\label{remark:generalization}
    Let $G$ be a fundamental pro-$p$ group of a finite injective graph of finitely generated pro-$p$ groups with vertex groups having the local retraction property and finite edge groups. The proof of Theorem \ref{thm:finitely-generated} can be adapted to prove that $G$ has the local retraction property provided that $(i)$ $G$ is virtually torsion-free; and for each finitely generated subgroup $H$ of $G$, $(ii)$ $H$ has only finitely many conjugacy classes of finite subgroups; $(iii)$ $H\cap\G(v)^g$ is finitely generated for each vertex $v$ and $g\in G$.
\end{remark}

\section*{Questions}

It is known in the abstract case that the local retraction property is not always stable under finite extensions, as shown by Minasyan in \cite[1.7]{minasyan2}. He proves that the lamplighter group $C_2^2\wr\Z$ has the local retraction property, but has an index 2 overgroup which does not. His construction can be easily adapted to the pro-$p$ case: let $\Zp$ act on $\Fp\fps{T}^2$ by multiplying each coordinate by $(1+T)$; one can show, as in \cite[9.5]{minasyan2}, that the corresponding semidirect product $G$ has the local retraction property. Let $\sigma$ act as $\begin{pmatrix}
        1 & 1 \\
        0 & 1
    \end{pmatrix}$ on $\Fp\fps{T}^2$ and trivially on $\Zp$ and consider the semidirect product $G\rtimes\langle\sigma\rangle$, which is an index $p$ overgroup of $G$. The proof of \cite[1.7]{minasyan2} applies in the pro-$p$ context to show $G\rtimes\langle\sigma\rangle$ does not have the local retraction property.

In \cite[11.3]{minasyan2}, Minasyan asks whether the local retraction property is stable under finite extensions for finitely generated linear groups over $\mathbb{C}$. The naive pro-$p$ analogue of this problem is trivially true since the only compact $p$-adic analytic groups with such property are virtually abelian (recall Corollary \ref{col:analytic/solvable}). It is natural to ask:

\begin{question}\label{question:finiteextensions}
    When is the local retraction property stable under finite extensions in the context of pro-$p$ groups?
\end{question}

We outline how to obtain the answer of the preceding question for the groups of Proposition \ref{thm:raags}. Let $\mathcal{A}$ denote the class of the right-angled Artin pro-$p$ groups with the local retraction property (see Proposition \ref{prop:raags}). If $G$ is a pro-$p$ group which is virtually $\mathcal{A}$, either $G$ is $(i)$ virtually $P\times\Zp^m$, with $P\in\mathcal{A}$; or $(ii)$ virtually a free pro-$p$ product of groups in $\mathcal{A}$. One can show by induction on $d(P)$ that $G$ has the local retraction property. In the first case the proof follows essentially from Proposition \ref{prop:directproduct}. In the latter, the pro-$p$ version of Stallings' decomposition theorem \cite{weigel} shows that $G$ splits over a finite $p$-group; \cite[1.6]{raags} shows that every finitely generated subgroup of $G$ is of type $\operatorname{FP}_\infty$ and since they are virtually obtained from the trivial group by direct products with $\Zp$ and free pro-$p$ products, they are of finite virtual cohomological dimension; hence \cite[Corollary 3]{KZ2} implies that every finitely generated subgroup of $G$ has only finitely many conjugacy classes of finite subgroups. Therefore it follows from Remark \ref{remark:generalization} that $G$ has the local retraction property. This shows that the answer to Question \ref{question:finiteextensions} is ``always'' for groups in $\mathcal{A}$.

As mentioned in the Introduction, Shusterman and Zalesskii \cite{demushkin} proved that non-solvable Demushkin groups have the local retraction property. We ask:

\begin{question}\label{question:demushkin}
    Let $G$ be a pro-$p$ group with an open non-solvable Demushkin subgroup. Does $G$ have the local retraction property?
\end{question}

We believe that the answer to the previous question would be an important step towards Question \ref{question:finiteextensions}.

Kochloukova and Zalesskii constructed pro-$p$ analogues of limit groups via extensions of centralizers in \cite{limit}. Let $\G_0$ be the class of finite rank free pro-$p$ groups. They inductively define the class $\G_n$ of pro-$p$ groups $G_n$ which are free pro-$p$ amalgamated products $G_{n-1}\amalg_C A$, where $G_{n-1}\in\G_{n-1}$, $C$ is a self-centralized procyclic subgroup of $G_{n-1}$ and $A$ is a free abelian pro-$p$ group of finite rank having $C$ as a direct factor. A \textit{limit pro-$p$ group} is a finitely generated subgroup of a group in some $\G_n$. They ask:

\begin{question}\label{question:limit}
    Do limit pro-$p$ groups have the local retraction property?
\end{question}

Remark \ref{remark:amalgams} shows that this property is not stable under free pro-$p$ products with procyclic amalgamation. The analogous problem was solved positively for abstract limit groups by Wilton \cite{wilton}. \\

\noindent\textit{Acknowledgements.} The author thanks Pavel Zalesskii for helpful discussions and proof writing suggestions. The author was supported by CAPES. Question \ref{question:demushkin} was asked to the author by Dessislava Kochloukova during a short talk in the meeting ``Group Theory and Applications'' in University of Brasília.

\bibliographystyle{amsalpha}
\bibliography{references}

\end{document}